\documentclass{amsart}

\usepackage{amsmath}
\usepackage{amssymb,amsfonts,amsthm}
\usepackage{graphicx}
\usepackage[colorlinks=true, allcolors=blue]{hyperref}
\usepackage[all]{xy}
\usepackage{color,xcolor}

\usepackage{mathrsfs}
\usepackage[all]{xy}
\usepackage{mathabx} 
\usepackage{mathtools}
\usepackage{mathbbol}

\usepackage{wasysym}
\usepackage{cancel}
\usepackage[normalem]{ulem}

\usepackage{mathtools}
\usepackage{mathbbol}
\usepackage{tikz}

\usepackage[backend=biber,style=alphabetic,maxalphanames=4,url=false]{biblatex}
\usepackage{ifthen}
\usepackage{tcolorbox}

\newtheorem{theorem}{Theorem}[section]
\newtheorem{lemma}[theorem]{Lemma}
\newtheorem{proposition}[theorem]{Proposition}
\newtheorem{corollary}[theorem]{Corollary}

\theoremstyle{definition}
\newtheorem{defn}[theorem]{Definition}

\theoremstyle{remark}

\newtheorem{example}[theorem]{Example}
\newtheorem*{claim}{Claim}
\newtheorem{fact}{Fact}

\newtheorem{problem}{Problem}

\def\N{\mathbb N}
\def\H{\mathcal H}

\def\C{\mathcal C}

\def\D{\mathcal D}
\def\A{\mathcal A}
\def\ah{\mathcal{AH}}

\def\U{\mathcal U}
\def\W{\mathcal W}
\def\Y{\mathcal Y}
\def\Isom{\mathrm{Isom}}

\def\stab{\mathrm{Stab}}

\def\diam{\mathrm{diam}}

\def\mcg{\mathrm{MCG}}

\title{Handlebody groups are strongly $\ah$-accessible}

\author{Renxing Wan}
\address{School of Mathematical Sciences,  Key Laboratory of MEA (Ministry of Education) \& Shanghai Key Laboratory of PMMP,  East China Normal University, Shanghai 200241, China P. R.}
\email{rxwan@math.ecnu.edu.cn}

\begin{document}

\begin{abstract}
    We give a characterization of generalized loxodromic elements in the handlebody group. Via this characterization, we construct a new graph $X$ by adding more edges to the disk graph. The new graph $X$ is shown to be hyperbolic and the handlebody group admits a cobounded and largest acylindrical action on $X$. We also obtain a witness-based distance formula for $X$. These results answer \cite[Problem 10]{AHHW25} and \cite[Problem 11]{AHHW25}.
\end{abstract}
\maketitle

\section{Introduction}

During the past decade, the study of acylindrically hyperbolic groups has become very active in geometric group theory. This definition is due to Osin, in \cite{Osi16}, and it unifies several previous notions of groups which admit a non-elementary action on a hyperbolic space satisfying certain properties. A well-known result is that the mapping class group $\mcg(\Sigma_g)$ of a closed oriented surface $\Sigma_g(g\ge 2)$ admits an acylindrical action on the curve graph $\C(\Sigma_g)$ \cite[Theorem 1.3]{Bow08}. As an important subgroup, the handlebody subgroup $\H_g$ inherits the acylindrical action on the curve graph. Since there are independent elements in $\H_g$ which restrict to pseudo-Anosov elements on $\Sigma_g=\partial V_g$ \cite{Car06, Hen20}, the subgroup action is non-elementary and hence $\H_g$ is also an acylindrically hyperbolic group. 

An element $h$ of an acylindrically hyperbolic group $G$ is a \textit{generalized loxodromic element} if there exists
an acylindrical action of $G$ on a (Gromov‑)hyperbolic space $X$ such that $h$ is loxodromic. In particular, \cite[Theorem 1.3]{Bow08} shows that pseudo‑Anosovs in $\H_g$ and $\mcg(\Sigma_g)$ are generalized loxodromic elements. For
$\mcg(\Sigma_g)$, there are no more generalized loxodromics \cite[Example 6.5(a)]{Osi16}, however, for $\H_g$, Andrew, Hensel, Hughes and Wade expect there may be more.

\begin{problem}\cite[Problem 10]{AHHW25}
    Describe the generalized loxodromic elements of $\H_g$.
\end{problem}

\begin{theorem}[Theorem \ref{Thm: GLE}]\label{IntroThm1}
    Let $g\ge 2$ and $\phi\in \H_g$ be a group element. Let $\D(V_g)$ be the disk graph.  Then the following are equivalent:
    \begin{enumerate}
        \item $\phi$ is a generalized loxodromic element in $\H_g$.
        \item $\phi$ is a loxodromic WPD element on $\D(V_g)$.
        \item $\phi$ is loxodromic on $\D(V_g)$ with $\stab_{\H_g}(\phi^{\pm})$ virtually cyclic.
        \item some pure power of $\phi$ restricts to a pseudo-Anosov mapping class on a witness $W$ and the kernel of $\rho_W: \stab_{\H_g}(W)\to \mcg(\widehat W)$ is finite.
    \end{enumerate}
\end{theorem}

\begin{corollary}[Example \ref{Exa1}]
    The set of generalized loxodromic elements in $\H_g$ contains non-trivial reducible mapping classes.
\end{corollary}

A group has a \textit{universal acylindrical action} if it admits an acylindrical action on a hyperbolic space
such that every generalized loxodromic element is loxodromic. The mapping class group action on the curve complex is an important example of a \textit{cobounded} universal acylindrical action. Such actions do not exist in general. Abbott showed that Dunwoody’s inaccessible group admits no universal acylindrical action \cite{Abb16}. Furthermore, Abbott, Balasubramanya and Osin show that there are subgroups of hyperbolic groups which have universal acylindrical actions (coming from the hyperbolic group) yet have no universal acylindrical action which is cobounded \cite[Theorem 7.3]{ABO19}.

\begin{problem}\cite[Problem 11]{AHHW25}\label{Intro: Plm}
    \begin{enumerate}
        \item Is there a cobounded acylindrical action of $\H_g$ for which every pseudo‑Anosov element acts loxodromically?
        \item Does $\H_g$ admit a universal acylindrical action? If so, can this action be chosen to be cobounded?
    \end{enumerate}
\end{problem}

Motivated by Theorem \ref{IntroThm1}, we define $\W$ to be the set of all witnesses for the disk graph and $$\Y=\{W\in \W: |\ker\rho_W|<\infty\}.$$ Fix $L\ge 2$. We construct a graph $X_L$ as follows: the vertex set of $X_L$ consists of all isotopy classes of meridians, and two vertices $x,y$ are connected by an edge exactly when $$\sup_{Y\in \Y}\diam_{\C(Y)}(\pi_Y(x)\cup\pi_Y(y))\le L.$$ Briefly speaking, the graph $X_L$ is obtained from the disk graph $\D(V_g)$ by adding edges to all pairs which have uniformly bounded projections to those witnesses in Theorem \ref{IntroThm1}. Analogous to the classical witness-based distance formula for the disk graph (see \cite[Theorem 19.9]{MS13} or Fact \ref{Fact}(5)), we have

\begin{theorem}[Theorem  \ref{Thm: DisFor}]\label{IntroThm2}
    For any sufficiently large $L$, there exists a constant $c_0=c_0(L)>0$ with the following property. For any $c\ge c_0$ any two vertices $x,y$ in $X_L$,
        $$d_{X}(x,y)=_{c}\sum_{Y\in \Y}[\diam_{\C(Y)}(\pi_Y(x)\cup\pi_Y(y))]_{c}$$
    where ``$=_c$'' denotes equality up to uniform additive and multiplicative constants, $\pi_Y$ denotes subsurface projection, $\diam_{\C(Y)}$ measures the diameter in the curve graph of $Y$, and $[\cdot]_c$ is the function which is $x$ if the argument is at least $c$, and zero otherwise.
\end{theorem}

If a universal acylindrical action dominates every other acylindrical action, then it is called a \textit{largest acylindrical action}. By \cite[Definition 7.5]{ABO19}, a group is called \textit{strongly $\ah$-accessible} if it admits a cobounded and largest acylindrical action on a hyperbolic graph. 
\begin{theorem}[Corollary \ref{Cor: HypSpace}+Theorem \ref{Thm: LarAcy}]\label{IntroThm3}
    For $g\ge 2$ and all sufficiently large $L$, the graph $X_L$ is hyperbolic and the action of $\H_g$ on $X_L$ is cobounded and largest acylindrical. In particular, $\H_g$ is strongly $\ah$-accessible.
\end{theorem}
The above result answers both parts of Problem \ref{Intro: Plm} affirmatively.

\subsection*{Structure of the paper}
The paper is organized as follows. In Section \ref{Sec: GLE}, we first recall some useful facts about the handlebody group and disk graph and then prove Theorem \ref{IntroThm1} in the order ``$(\ref{GLE})\Rightarrow (\ref{stable})\Rightarrow (\ref{witness})\Rightarrow (\ref{WPD})\Rightarrow (\ref{GLE})$''. In Section \ref{Sec: UniAcy}, we first prove some useful finiteness results. Then we take \cite[Theorem 3.15]{MS13} as a criterion to prove the hyperbolicity of $X_L$ and exploit the Behrstock inequality to prove Theorem \ref{IntroThm2} in the end of subsection \ref{Subsec: Hyperbolicity}. Finally, in subsections \ref{Subsec: Acylindricity} and \ref{subsec: AH-aceesible}, we show that the action $\H_g\curvearrowright X_L$ is acylindrical and dominates every other acylindrical action of $\H_g$, which completes the proof of Theorem \ref{IntroThm3}.

\subsection*{Acknowledgments}
We are grateful to Yongsheng Jia for many helpful discussions on the first draft. R. W. is supported by NSFC No. 12601121 and in part by Science and Technology Commission of Shanghai Municipality (No. 22DZ2229014).

\subsection*{AI disclosure}
During the preparation of the initial draft, we did not use AI. After the initial draft had been completed, we used AI for creating figures and polishing certain expressions and grammatical aspects of the manuscript.

\section{Characterizations of generalized loxodromic elements}\label{Sec: GLE}
In this section, we fix $g\ge 2$. Let $V_g$ be the genus-$g$ handlebody and $\H_g$ its mapping class group. An essential simple closed curve $\alpha$ on $\partial V_g$ is a \textit{meridian} if it bounds a properly embedded disk in $V_g$. Let $\D(V_g)$ be the \textit{disk graph} whose vertices are all isotopy classes of meridians and two vertices are connected if they have disjoint representatives in $\partial V_g$. We denote by $d_{\D}$ the path metric on $\D(V_g)$. It is clear that $\D(V_g)$ can be seen as a subgraph of the curve graph $\C(\partial V_g)$ and that $\H_g$ admits an isometric action on $\D(V_g)$. More useful facts about $\H_g$ and $\D(V_g)$ are collected as follows.

For the definition of ``witness'', we refer to \cite{MS13} (where they are called ``holes'', but the terminology ``witness'' is becoming more common). In this paper, a \textit{witness} is a connected essential subsurface of $\partial V_g$ with a positive complexity on which the subsurface projection of meridians is always nonempty. For any witness $W$ and any two vertices $x,y\in \D(V_g)^0$,  we follow the terminology used in \cite[Section 4.1]{MS13} and denote $$d_W(x,y):=\diam_{\C(W)}(\pi_W(x)\cup\pi_W(y)).$$

\begin{fact}\label{Fact}
    \begin{enumerate}
        \item \cite{Zim81,Zim92} Every finite subgroup of $\H_g$ has order at most $12(g-1)$.
        \item \cite[Section 5]{Hen20} There are three kinds of important elements in $\H_g$:
        \begin{itemize}
            \item (Meridional Dehn twist) Let $m$ be a meridian in $\partial V_g$. Then the Dehn twist $T_{m}$ around $m$ belongs to $\H_g$;
            \item (Annulus twist) Let $A$ be a properly embedded annulus in $V_g$ with $\partial A=\alpha\sqcup\beta$. Then the annulus twist $T_{\alpha}T_{\beta}^{-1}$ around $A$ belongs to $\H_g$;
            \item ($I$-bundle map) Take $V_g = S \times [0, 1]$ as a trivial interval bundle where $S$ is a surface with boundary. If $\phi$ is any orientation-preserving homeomorphism of $S$, we obtain an orientation-preserving homeomorphism $\phi\times Id$ of $V_g$ . The isotopy class of this homeomorphism defines an element of $\H_g$.
        \end{itemize}
        \item \cite[Section 8.1]{Hen20} The natural action of $\H_g$ on $\D(V_g)$ is cocompact. 
        \item \cite[Theorem 20.4]{MS13} The disk graph $\D(V_g)$ is hyperbolic.
        \item \cite[Theorem 19.9]{MS13} For large enough $K$ and any two vertices $x,y\in \D(V_g)^0$, we have the following witness-based distance formula, 
        \begin{equation}\label{Equ: DisFor}
            d_{\D}(x,y)=_K\sum_{Y\in \W}[d_Y(x,y)]_K.
        \end{equation}
    \end{enumerate}
\end{fact}

For any connected orientable compact surface $S$, we denote by $\widehat S$ the surface obtained from $S$ by capping each boundary component to a puncture. Suppose that $S$ is a connected subsurface of $\partial V_g$. We denote by $$\rho_S: \stab_{\H_g}(S)\to \mcg(\widehat S)$$ the composite homomorphism of the boundary restriction and the capping homomorphism \cite[Proposition 3.19]{FM12}.  

Suppose that a group $G$ acts by isometries on two metric spaces $X,Y$. Following \cite[Definition 3.1]{ABO19}, we say $G\curvearrowright Y$ \textit{dominates} $G\curvearrowright X$ if there exist $x\in X, y\in Y$ and a constant $C>0$ such that $$d_X(x,hx)\le Cd_Y(y,hy)+C$$ for all $h\in G$.
\begin{lemma}\cite[Proposition 4.13]{ABO19}\label{Lem: Dominance}
    Let $G$ be a group acting cocompactly on a connected graph $\Delta$ and let $\A$ be a set of actions of $G$ on metric spaces. Suppose that for every vertex $v\in V(\Delta)$ and every action $G\curvearrowright X\in \A$, the induced action of the stabilizer $\stab_G(v)\curvearrowright X$ has bounded orbits. Then any action in $\A$ is dominated by $G\curvearrowright \Delta$.
\end{lemma}

The first important observation is that any acylindrical action of $\H_g$ is dominated by $\H_g\curvearrowright \D(V_g)$.

\begin{lemma}\label{Lem: GLEToLE}
    If $\phi\in \H_g$ is a generalized loxodromic element, then $\phi$ is a loxodromic element on $\D(V_g)$. Let $\phi^+$ (resp. $\phi^-$) be the attracting (resp. repelling) fixed point of $\phi$ in $\partial \D(V_g)$. Then $\stab_{\H_g}(\phi^{\pm})$ is virtually cyclic. 
\end{lemma}
\begin{proof}
    Let $G=\H_g$. By definition, there is an acylindrical action of $G$ on some hyperbolic space $X$ such that $\phi$ is a loxodromic element on $X$. We will exploit Lemma \ref{Lem: Dominance} to show that the action $G\curvearrowright X$ is dominated by the action $G\curvearrowright \D(V_g)$.

    Let $\alpha\in \D(V_g)$ be the isotopy class of a  meridian. The induced subgroup action $\stab_G(\alpha)\curvearrowright X$ is also acylindrical. Since $\stab_G(\alpha)$ is not virtually cyclic and (up to taking an index-2 subgroup) contains an infinite center, eg. the cyclic subgroup generated by the meridian Dehn twist $T_{\alpha}$, \cite[Example 7.8]{ABO19} implies that the induced action $\stab_G(\alpha)\curvearrowright X$ has a bounded orbit. Hence, by Lemma \ref{Lem: Dominance}, $G\curvearrowright X$ is dominated by $G\curvearrowright \D(V_g)$. It follows that $\phi$ is also loxodromic on $\D(V_g)$.

    Let $\{\phi^{\pm}\}$ be the fixed points of $\phi$ in the Gromov boundary $\partial \D(V_g)$ and $H=\stab_{\H_g}(\phi^{\pm})$. Since the action $H\curvearrowright \D(V_g)$ is lineal, i.e. the limit set $\Lambda H=\{\phi^+,\phi^-\}$, the above dominance relation shows that $H\curvearrowright X$ is either elliptic or lineal. Since the induced subgroup action $H\curvearrowright X$ is acylindrical and $\phi\in H$ is loxodromic on $X$, by \cite[Theorem 1.1]{Osi16}, one gets that $H$ is virtually cyclic.
\end{proof}


For any $\phi\in \H_g$, we denote by $\partial \phi$ the restriction of $\phi$ on the boundary $\partial V_g$. Accordingly, we say $\phi\in \H_g$ is pseudo-Anosov (resp. reducible) if $\partial \phi\in \mcg(\partial V_g)$ is pseudo-Anosov (resp. reducible).

\begin{theorem}\cite[Theorem 1.3]{Che26}\label{Thm: Chesser}
    An element $\phi\in \H_g$ is loxodromic on $\D(V_g)$ if and only if some pure power of $\partial\phi$ restricts to a pseudo-Anosov mapping class on a witness for $\D(V_g)$.
\end{theorem}

\begin{lemma}\label{Lem: M1}
    There is a constant $M\ge 0$ such that for any two vertices $x,y\in \D(V_g)^0$, there exists a path $P(x,y)\subset \D(V_g)$ containing $x$ and $y$ such that
\begin{itemize}
    \item the two conditions in \cite[Theorem 3.15]{MS13} (also see Theorem \ref{Thm: HypCriterion}) hold for $X=\D(V_g)$ and
    \item the Hausdorff distance between $P(x,y)$ and any geodesic from $x$ to $y$ is bounded above by $M$ and
    \item for any witness $W$, the projection $\pi_W(P(x,y))$ is an $M$–unparameterized quasi-geodesic.
\end{itemize}
\end{lemma}
\begin{proof}
    The first and third items are given by the proof of  \cite[Theorem 20.2]{MS13}. The second item follows from \cite[Proposition 3.1]{Bow14}.
\end{proof}

Recall that $\Y$ is the set of witnesses $W$ such that $\ker\rho_W$ is finite.
\begin{lemma}\label{Lem: MorseToWitness}
    If $\phi\in \H_g$ is loxodromic on $\D(V_g)$ with $\stab_{\H_g}(\phi^{\pm})$ virtually cyclic, then some pure power of $\partial\phi$ restricts to a pseudo-Anosov mapping class on a witness $W\in \Y$.
\end{lemma}
\begin{proof}
    By Theorem \ref{Thm: Chesser}, some pure power of $\partial\phi$, say $\partial\phi^k$, restricts to a pseudo-Anosov mapping class on a witness $W$. Fix a basepoint $m\in \D(V_g)$. Denote $m_i=\partial\phi^{ki}m\in \D(V_g)$. Note that $\partial\phi^k$ induces a loxodromic isometry on $\C(W)$. Then $d_W(m,m_i)\to \infty$ as $i\to \infty$. 
    
    Let $h\in \ker\rho_W$. For any $i\ge 1$,  $\pi_W(hm_i)=\pi_W(m_i)$. Let $P(m_i,hm_i)\subset \D(V_g)$ be the path given by Lemma \ref{Lem: M1} and $\gamma_i\subset \D(V_g)$ be a geodesic from $m_i$ to $hm_i$. By the third item of Lemma \ref{Lem: M1} and the Morse lemma, $\pi_W(P(m_i,hm_i))$ is uniformly bounded for all $i\ge 1$. Hence, $d_W(m,P(m_i,hm_i))\to \infty$ as $i\to \infty$. By the witness-based distance formula (\ref{Equ: DisFor}) and the second item of Lemma \ref{Lem: M1}, $d_{\D}(m,P(m_i,hm_i))$ and $ d_{\D}(m,\gamma_i)$ go to infinity as $i\to \infty$. It follows from the hyperbolic geometry that the limit points of $\{m_i\}$ coincide with those of $\{hm_i\}$. Hence, $h\{\phi^{\pm}\}=\{\phi^{\pm}\}$ and then $\ker\rho_W\le \stab_{\H_g}(\phi^{\pm})$. Since $\ker\rho_W\cap \langle \phi\rangle=\{1\}$ and $\langle \phi\rangle$ is of finite index in $\stab_{\H_g}(\phi^{\pm})$, we obtain that $\ker\rho_W$ is finite. This completes the proof.
\end{proof}

A closely related notion with generalized loxodromic elements is the following.
\begin{defn}\cite{BF02}\label{Def: WPD}
    Let $G$ be a group acting on a hyperbolic space $X$, $h$ an element of $G$. One says that $h$ satisfies the \textit{weak proper discontinuity} condition (or $h$ is a \textit{WPD} element) if for every $\epsilon > 0$ and every $x\in X$, there exists $n = n(\epsilon)$ such that $$|\{g\in G: d(x,gx)\le \epsilon, \quad d(h^nx,gh^nx)\le \epsilon\}|<\infty.$$
\end{defn}

\begin{lemma}[Uniform acylindrical actions]\label{Lem: UniAcy}
    For any $\epsilon>0$, there exist $N=N(\epsilon), C=C(\epsilon)>0$ such that for any $W\in \Y$ and two vertices $x,y\in \D(V_g)^0$ with $d_{W}(x,y)\ge C$, $$|\{\rho_W(h): h\in \stab_{\H_g}(W) \text{ satisfies } d_{W}(x,hx)\le \epsilon\text{ and } d_{W}(y,hy)\le \epsilon\}|\le N.$$
\end{lemma}
\begin{proof}
    By \cite[Theorem 1.3]{Bow08}, for a connected orientable surface $S$ with the complexity $\xi(S)> 1$, the mapping class group $\mcg(\widehat S)$ admits an acylindrical action on the curve graph $\C(S)$ and the acylindricity constants $N,C$ depend only on $\epsilon$ and the topological type of $S$. For $S$ with the complexity $\xi(S)=1$, the same conclusion  holds by \cite[Theorem G(2) and K]{BHS17}. Since there are only finitely many topological types of witnesses in $\Y$, the conclusion follows.
\end{proof}

\begin{theorem}\label{Thm: GLE}
    Let $\phi\in \H_g$. The following are equivalent:
    \begin{enumerate}
        \item\label{GLE} $\phi$ is a generalized loxodromic element.
        \item\label{WPD} $\phi$ is a loxodromic WPD element on $\D(V_g)$.
        \item\label{stable} $\phi$ is loxodromic on $\D(V_g)$ with $\stab_{\H_g}(\phi^{\pm})$ virtually cyclic.
        \item\label{witness} some pure power of $\partial\phi$ restricts to a pseudo-Anosov mapping class on a witness $W\in \Y$.
    \end{enumerate}
\end{theorem}
\begin{proof}
    We prove the following cycle of implications ``$(\ref{GLE})\Rightarrow (\ref{stable})\Rightarrow (\ref{witness})\Rightarrow (\ref{WPD})\Rightarrow (\ref{GLE})$''. The implication ``$(\ref{GLE})\Rightarrow (\ref{stable})$'' follows from Lemma \ref{Lem: GLEToLE}. The implication ``$(\ref{stable})\Rightarrow (\ref{witness})$'' follows from Lemma \ref{Lem: MorseToWitness}. And the implication ``$(\ref{WPD})\Rightarrow (\ref{GLE})$'' follows from \cite[Theorem 1.4]{Osi16}. It remains to prove that ``$ (\ref{witness})\Rightarrow (\ref{WPD})$''.

    By Theorem \ref{Thm: Chesser}, $\phi$ is a loxodromic element on $\D(V_g)$. It remains to show the WPD condition of $\phi$ on $\D(V_g)$. Fix a basepoint $m\in \D(V_g)^0$. Suppose that $\partial\phi^k$ restricts to a pseudo-Anosov mapping class on some $W\in \Y$. Denote $m_i=\partial\phi^{ki}m$ for $i\ge 1$. For any $\epsilon>0$, let $n\ge 1$ such that 
    $$d_W(m,m_{n})>B=\max\{2\epsilon K+3K, C(2\epsilon K+2K)\}$$ where $K$ is given by the witness-based distance formula (\ref{Equ: DisFor}) and $C$ is given by Lemma \ref{Lem: UniAcy}. Denote $$H_{\epsilon}(m,m_{n})=\{h\in \H_g: d_{\D}(m,hm)\le \epsilon,\ d_{\D}(m_n,hm_n)\le \epsilon\}.$$ It suffices to show that $H_{\epsilon}(m,m_n)$ is finite.
    
    Let $h\in H_{\epsilon}(m,m_n)$. Clearly $d_{\D}(h^{-1}m,m),d_{\D}(h^{-1}m_n,m_n)\le \epsilon$. By the witness-based distance formula (\ref{Equ: DisFor}), $d_W(h^{-1}m,m)\le \epsilon K+K$ and $d_W(h^{-1}m_n,m_n)\le \epsilon K+K$. Combining the triangle inequality gives 
    \begin{align*}
        d_{hW}(m,m_n)&\ge d_{hW}(hm,hm_n)-d_{hW}(m,hm)-d_{hW}(m_n,hm_n)\\ &=d_{W}(m,m_n)-d_{W}(h^{-1}m,m)-d_{W}(h^{-1}m_n,m_n)>B-2(\epsilon K+K)\ge K.
    \end{align*}
    By the witness-based distance formula (\ref{Equ: DisFor}), the above estimate shows that $|H_{\epsilon}(m,m_n)W|$ is finite.

    Fix $h_0\in H_{\epsilon}(m,m_n)$. Let $h_1\in H_{\epsilon}(m,m_n)$ such that $h_0W=h_1W$. Denote $h'=h_0^{-1}h_1$. Then $h'\in \stab_{\H_g}(W)$. By the triangle inequality, $$d_W(m,h'm)\le 2\epsilon K+2K \text{ and } d_W(m_n,h'm_n)\le 2\epsilon K+2K.$$ Recall that $d_W(m,m_n)>B\ge C(2\epsilon K+2K)$. By Lemma \ref{Lem: UniAcy}, the number of such $h'$ is bounded above by $N(2\epsilon K+2K)|\ker\rho_W|$. Therefore, $$|H_{\epsilon}(m,m_n)|\le N(2\epsilon K+2K)|\ker\rho_W||H_{\epsilon}(m,m_n)W|<\infty$$ which completes the proof.
\end{proof}

As a corollary of Theorem \ref{Thm: GLE}, there are indeed more generalized loxodromic elements in $\H_g$ than $\mcg(\Sigma_g)$. One example is that
\begin{example}\label{Exa1}
    Let $S$ be a torus with $g-1$ boundary circles. Consider the $I$-bundle structure $V_g=S\times [0,1]$. Denote $W=S\times\{0\}$ and $W'=S\times\{1\}$. Since $W,W'$ are $\pi_1$-injective, they are incompressible in $V_g$. Since $\overline{\partial V_g-W-W'}=\partial S\times [0,1]$ consists of annuli whose core curves are non-meridians, we know that $W,W'$ are witnesses. Let $\phi$ be a pseudo-Anosov homeomorphism on $W$ and $\tilde \phi$ be the $I$-bundle map induced by $\phi$ (see Fact \ref{Fact}(2)). 

    Let $h\in \ker\rho_W$. Clearly $h$ fixes both $W$ and $W'$. Note that the inclusions of $W,W'$ in $V_g$ induce isomorphisms on the first homology groups $H_1(W)\cong H_1(V_g)\cong H_1(W')$ and $h$ acts as a trivial element on $H_1(W)$. So $h$ acts trivially on $H_1(W')$, too. By \cite[Theorem 8.8]{FM12}, up to taking a power, $h^k$ is a finite product of Dehn twists around boundary curves in $\partial W$. Since these boundary curves are non-meridians, by \cite[Theorem 1.1]{McC06}, $h^k=1$ in $\H_g$. By Fact \ref{Fact}(1), $|\ker\rho_W|\le 12(g-1)$. In conclusion, $\tilde \phi$ restricts to a pseudo-Anosov map on a witness $W\in \Y$. By Theorem \ref{Thm: GLE}, $\tilde \phi$ is a generalized loxodromic element in $\H_g$. But $\tilde \phi$ is reducible since it fixes $\partial W$. 
\end{example}

\section{Construction of the largest acylindrical action}\label{Sec: UniAcy}
In this section, we keep all settings in Section \ref{Sec: GLE}. Fix $g\ge 2$. Let $V_g$ be the genus-$g$ handlebody and $\H_g$ its mapping class group. Recall that $\W$ is the set of all witnesses for the disk graph. For $W\in \W$, recall that $\rho_W$ is a homomorphism from $\stab_{\H_g}(W)$ to $\mcg(\widehat W)$ and $\Y=\{W\in \W: |\ker\rho_W|<\infty\}.$ 
Note that $\partial V_g\in \Y$ since the boundary restriction induces a monomorphism from $\H_g$ to $\mcg(\partial V_g)$.
\begin{lemma}\label{Lem: Inclusion}
    Let $W\in \W$ (resp. $\Y$) and $Y\subset \partial V_g$ be a subsurface containing $W$. Then $Y\in \W$ (resp. $\Y$).
\end{lemma}
\begin{proof}
    We only consider the case that $W$ is a proper subsurface of $Y$. By the definition of a witness, every meridian intersects $W$ non-trivially. Since $W\subset Y$, every meridian intersects $Y$ non-trivially. Hence, $Y$ is a witness. Let $h\in \ker\rho_Y$. The definition of $\rho_Y$ implies that $h$ restricts to the identity map on any proper subsurface of $Y$. This shows that $h\in \ker\rho_W$. Hence, the finiteness of $\ker\rho_Y$ follows from the finiteness of $\ker\rho_W$.
\end{proof}



Fix $L\ge 2$. We construct a graph $X_L$ whose vertices are all isotopy classes of meridians and two vertices $x,y$ are connected by an edge exactly when $\sup_{Y\in \Y}d_Y(x,y)\le L$. Since subsurface projections keep the disjointness of two closed curves and $\D(V_g)$ is connected, it follows that $X_L$ is connected and $X_L$ can be obtained from $\D(V_g)$ by adding more edges. Let $d_X$ be the path metric on $X_L$. Clearly $d_X\le d_{\D}$ and $\H_g$ admits an isometric action on $X_L$.

From the construction of $X_L$, one gets immediately
\begin{lemma}\label{Lem: Lipschitz}
    For any $x,y\in X_L$ and $Y\in \Y$, $d_Y(x,y)\le Ld_X(x,y).$
\end{lemma}

To show that the action $\H_g\curvearrowright X_L$ is a largest acylindrical action on a hyperbolic graph, the first step is to obtain the following finiteness result.

\begin{lemma}\label{Lem: FiniteW}
    There exists an integer $K_0>0$ with the following property. For any integer $R\ge 1$, there exists $M_0=M_0(R)>0$  such that if two vertices $x,y\in \D(V_g)^0$ satisfy $\sup_{Y\in \Y}d_Y(x,y)\le R$, then 
    \begin{enumerate}
        \item at most $M_0(R)$ members $Y \in \Y$ satisfy $d_Y(x, y) > K_0$, and 
        \item there are at most $M_0(R)$ witnesses $U_i \in \W\setminus \Y$ such that every $W \in \W\setminus \Y$ with $d_W (x, y) > K_0$ is contained in some $U_i$.
    \end{enumerate}  
\end{lemma}
\begin{proof}
    Let $B>0$ be the uniform bounded geodesic image constants for all witness pairs (see \cite[Theorem 3.1]{MM00}). Let $K_0=\lfloor B\rfloor+5$. 

    We first prove the second item. Let $\gamma_0\subset \C(\partial V_g)$ be a geodesic from $x$ to $y$. Let $\U$ be the subset of all witnesses $U_i\in \W\setminus\Y$ such that $U_i$ is a component of $\partial V_g-\{v\}$ for $v\in \gamma_0$. Let $W\in \W\setminus\Y$ satisfy $d_W(x,y)>K_0$. Suppose that every vertex in $\gamma_0$ intersects $W$ non-trivially. Then the bounded geodesic image theorem, i.e. \cite[Theorem 3.1]{MM00}, shows that $d_W(x,y)\le B<K_0$ which is a contradiction. Hence, some vertex, say $v_0$, in $\gamma_0$ misses $W$. Let $U$ be the component of $\partial V_g-\{v_0\}$ which contains $W$. By Lemma \ref{Lem: Inclusion}, $U\in \W\setminus\Y$. Hence, $U\in \U$ and $|\U|\le 3(R+1)$.
    
    Now we turn to the first item. Let $Y\in \Y$ such that $d_Y(x,y)> K_0$. Denote $Y_0=\partial V_g$. If $Y=Y_0$, then the procedure terminates. Otherwise $Y$ is a proper subsurface of $Y_0$. Let $\gamma_0\subset \C(\partial V_g)$ be a geodesic from $x$ and $y$. As discussed above, some vertex, say $v_0$, in $\gamma_0$ misses $Y$. Let $Y_1$ be the component of $Y_0-\{v_0\}$ which contains $Y$. By Lemma \ref{Lem: Inclusion}, $Y_1\in \Y$. If $Y_1=Y$, then this procedure terminates. Otherwise $Y$ is a proper subsurface of $Y_1$. Let $x_1\in\pi_{Y_1}(x), y_1\in\pi_{Y_1}(y)$ and $\gamma_1\subset \C(Y)$ be a geodesic from $x_1$ and $y_1$. Since $x$ (resp. $y$) is disjoint from $x_1$ (resp. $y_1$), by \cite[Lemma 4.5]{MS13}, we know $$d_Y(x,x_1)\le 2, \ d_Y(y,y_1)\le 2.$$ If every vertex in $\gamma_1$ intersects $Y$ non-trivially, then the bounded geodesic image theorem shows that $d_Y(x_1,y_1)\le B$ and then $d_Y(x,y)\le B+4<K_0$. This is a contradiction to the assumption of $Y$. Hence, some vertex, say $v_1$, in $\gamma_1$ misses $Y$. Let $Y_2$ be the component of $Y_1-\{v_1\}$ which contains $Y$. Since there are at most $3g-3$ pairwise disjoint non-isotopic essential simple closed curves in $\partial V_g$, repeating the above procedure gives that $Y=Y_n$ for some $0\le n\le 3g-3$. By assumption, the length of $\gamma_i$ does not exceed $R$ for $0\le i\le n-1$. Therefore, the possibilities of such $W$ is at most $(R+1)^{3g-3}$. Since $(R+1)^{3g-3}\ge 3(R+1)$, letting $M_0=(R+1)^{3g-3}$ completes the proof.
\end{proof}

\subsection{Hyperbolicity of $X_L$}\label{Subsec: Hyperbolicity}

To show the hyperbolicity of $X_L$, we need the following criterion.
\begin{theorem}\cite[Theorem 3.15]{MS13}\label{Thm: HypCriterion}
    Suppose $X$ is a graph where all edges have length one. Then $X$ is Gromov hyperbolic if and only if there is a constant $M\ge 0$ and, for all unordered pairs $x,y\in X^0$ there is a connected subgraph $P(x,y)\subset X$ containing $x$ and $y$, with the following properties.
    \begin{itemize}
        \item(Local)  If $d_X (x, y) \le 1$, then $P(x,y)$ has diameter at most $M$.
        \item(Slim triangles) For all $x, y, z \in X^0$ the subgraph $P(x,y)$ is contained in an $M$–neighborhood of $P(x,z)\cup P(z,y)$.
    \end{itemize}
\end{theorem}

For any two vertices $x,y\in \D(V_g)^0$, let $M_1>0$ and $P(x,y)$ be given by Lemma \ref{Lem: M1}. As a result, $\pi_W(P(x,y))$ is an $M_1$-unparametrized quasi-geodesic for any $W\in \W$. Since $\C(W)$ is uniformly hyperbolic (see \cite[Theorem 1.1]{HPW15}), the Morse Lemma gives a constant $A=A(M_1)>0$ such that $\pi_W(P(x,y))$ and any geodesic in $\C(W)$ from $\pi_W(x)$ to $\pi_W(y)$ lie in the $A$-neighborhood of each other. 

\begin{lemma}\label{Lem: A1}
    There exists a constant $A_1>0$ with the following property. For any two vertices $x,y\in \D(V_g)^0$ and any $W\in \W$, we have $$d_W(x,u)+d_W(u,y)\le d_W(x,y)+A_1$$ where $u$ is a vertex in either $P(x,y)$ or a geodesic in $\D(V_g)$ from $x$ to $y$ 
\end{lemma}
\begin{proof}
    Let $\gamma\subset \D(V_g)$ be a geodesic from $x$ to $y$ and $u\in \gamma$. If $u\in P(x,y)$, then the conclusion follows from \cite[Lemma 3.12]{MS13}. Now suppose that $u\in \gamma$. Let $M_1>0$ and $P(x,y)$ be given by Lemma \ref{Lem: M1}. As a result of Lemma \ref{Lem: M1}, there exists $u'\in P(x,y)$ such that $d_{\D}(u,u')\le M_1$ and $\pi_W(P(x,y))$ is an $M_1$-unparametrized quasi-geodesic. Let $K>0$ be given by the witness-based distance formula (\ref{Equ: DisFor}). Then $d_{W}(u,u')\le M_1K+K$. Let $\gamma_W\subset \C(W)$ be a geodesic from $\pi_W(x)$ to $\pi_W(y)$. By the Morse Lemma, there exists $u_W\in \gamma_W$ such that $d_W(u_W,u')\le A$. Hence, by the triangle inequality, we have $$d_W(u,u_W)\le d_W(u,u')+d_W(u',u_W)\le A+M_1K+K$$ and then $$d_W(x,u)+d_W(u,y)\le d_W(x,u_W)+d_W(u_W,y)+2d_W(u_W,u)\le d_W(x,y)+2(A+M_1K+K).$$
\end{proof}

From now on, we fix $L\ge K_0+2A+2A_1$ where $K_0$ is given by Lemma \ref{Lem: FiniteW} and $A_1$ is given by Lemma \ref{Lem: A1}. 

Note that $P(x,y)$ is also a path containing $x$ and $y$ in $X_L$. In order to apply Theorem \ref{Thm: HypCriterion}, we need the following key lemma.

\begin{lemma}\label{Lem: Path}
    For any $R>0$, there exists $M_2=M_2(R)>0$ such that if $\sup_{Y\in \Y}d_Y(x,y)\le R$ for $x,y\in X_L$, then $\diam_{X_L}(P(x,y))\le M_2$.
\end{lemma}
\begin{proof}
    Let $u,v\in P(x,y)$ such that $d_X(u,v)=\diam_{X_L}(P(x,y))$. For any $Y\in \Y$, denote by $\gamma_Y\subset \C(Y)$ a geodesic connecting $\pi_Y(x)$ and $\pi_Y(y)$.  The above discussions show that there exist $u_Y,v_Y\in \gamma_Y$ such that $$d_{\C(Y)}(\pi_Y(u),u_Y)\le A, \ d_{\C(Y)}(\pi_Y(v),v_Y)\le A.$$
    See Figure \ref{fig: projections}(a) for an illustration.
    By the triangle inequality, one gets that $$\sup_{Y\in \Y}d_Y(u,v)\le \sup_{Y\in \Y}(d_{\C(Y)}(\pi_Y(u),u_Y)+d_{\C(Y)}(u_Y,v_Y)+d_{\C(Y)}(\pi_Y(v),v_Y))\le R+2A.$$
    If $R\le K_0$, then $R+2A< L$ and the construction of $X_L$ tells that $d_X(u,v)=1$. If $R>K_0$, then by Lemma \ref{Lem: FiniteW}, there exists $M=M_0(R+2A)>0$ such that the set $B=\{W\in \Y: d_W(u,v)> K_0\}$ has a cardinality at most $M$. Denote $B=\{W_1,\cdots,W_n\}$ for some $n\le M$.  

    For each $1\le i\le n$, we denote by $\gamma_i\subset \C(W_i)$ a geodesic connecting $\pi_{W_i}(u)$ and $\pi_{W_i}(v)$. Denote $n_i=\lfloor\frac{d_{W_i}(u,v)}{K_0}\rfloor +1$. Then there exist $w_{i,0}=\pi_{W_i}(u),w_{i,1},\cdots,w_{i,n_i}=\pi_{W_i}(v)\in \gamma_i$ such that $d_{\C(W_i)}(w_{i,j-1},w_{i,j})=K_0$ for $1\le j\le n_i-1$ and $d_{\C(W_i)}(w_{i,n_i-1},w_{i,n_i})\le K_0$. See Figure \ref{fig: projections}(b) for an illustration. Let $P(u,v)\subseteq P(x,y)$ be the subpath from $u$ to $v$. Then $\pi_{W_i}(P(u,v))$ is also an $M_1$-unparametrized quasi-geodesic from $\pi_{W_i}(u)$ to $\pi_{W_i}(v)$. By the Morse Lemma, there exists $u_{i,0}=u,u_{i,1},\cdots,u_{i,n_i}=v\in P(u,v)$ such that $d_{\C(W_i)}(\pi_{W_i}(u_{i,j}),w_{i,j})\le A$ for all $0\le j\le n_i$. By the triangle inequality, $$d_{W_i}(u_{i,j-1},u_{i,j})\le K_0+2A,\ \forall 1\le j\le n_i.$$

    \begin{figure}[htbp]
\centering
\definecolor{projcurve}{RGB}{15,78,122}
\definecolor{projstep}{RGB}{161,68,16}
\resizebox{\linewidth}{!}{%
\begin{tikzpicture}[
  x=1bp,y=1bp,line cap=round, line join=round,
  every node/.style={font=\footnotesize,inner sep=0.7bp},
  track/.style={draw=projcurve,line width=1.1bp},
  geo/.style={draw=black!80,line width=0.72bp},
  projseg/.style={draw=projstep,line width=1.6bp},
  gap/.style={draw=black!80,line width=0.62bp,dash pattern=on 2.3bp off 1.9bp},
  onpath/.style={circle,fill=projcurve,draw=white,line width=0.45bp,
                  inner sep=0pt,minimum size=4.6bp},
  ongeo/.style={circle,draw=projstep,fill=white,line width=0.95bp,
                 inner sep=0pt,minimum size=3.65bp},
  endpt/.style={circle,fill=black,inner sep=0pt,minimum size=3.2bp}]
  \path[use as bounding box] (-3,-35) rectangle (420,43);
  \begin{scope}
    \coordinate (x) at (14,0);
    \coordinate (y) at (186,0);
    \coordinate (u) at (54,28);
    \coordinate (v) at (147,26);
    \coordinate (a) at (59,0);
    \coordinate (b) at (141,0);
    \draw[geo] (x) -- (y);
    \draw[projseg] (a) -- (b);
    \draw[gap] (u) -- node[left=2bp] {$\leq A$} (a);
    \draw[gap] (v) -- node[right=2bp] {$\leq A$} (b);
    \draw[track] (x) .. controls (28,7) and (35,30) .. (u)
      .. controls (73,26) and (77,19) .. (94,22)
      .. controls (113,25) and (121,34) .. (v)
      .. controls (164,21) and (168,5) .. (y);
    \node at (3,1) {$\gamma_Y$};
    \node[text=projcurve] at (100,12) {$\pi_Y(P(x,y))$};
    \node[onpath] at (u) {};
    \node[onpath] at (v) {};
    \node[above=3bp] at (u) {$\pi_Y(u)$};
    \node[above=3bp] at (v) {$\pi_Y(v)$};
    \node[endpt] at (x) {};
    \node[endpt] at (y) {};
    \node[ongeo] at (a) {};
    \node[ongeo] at (b) {};
    \node at (14,-9)  {$\pi_Y(x)$};
    \node at (59,-9)  {$u_Y$};
    \node[text=projstep] at (100,-9) {$\leq R$};
    \node at (141,-9) {$v_Y$};
    \node at (186,-9) {$\pi_Y(y)$};
    \node[font=\small] at (100,-26) {(a)\quad $d_Y(u,v)\leq R+2A$};
  \end{scope}
  \draw[black!25,line width=0.4bp] (208.5,-30) -- (208.5,36);
  \begin{scope}[shift={(217,0)}]
    \coordinate (r) at (14,0);
    \coordinate (s) at (186,0);
    \coordinate (p) at (69,28);
    \coordinate (q) at (142,26);
    \coordinate (c) at (75,0);
    \coordinate (d) at (136,0);
    \draw[geo] (r) -- (s);
    \draw[projseg] (c) -- (d);
    \draw[gap] (p) -- node[left=2bp] {$\leq A$} (c);
    \draw[gap] (q) -- node[right=2bp] {$\leq A$} (d);
    \draw[track] (r) .. controls (29,12) and (28,7) .. (42,18)
      .. controls (54,27) and (59,30) .. (p)
      .. controls (84,25) and (89,20) .. (104,23)
      .. controls (119,26) and (130,31) .. (q)
      .. controls (163,17) and (164,8) .. (s);
    \node at (3,1) {$\gamma_i$};
    \node[text=projcurve] at (105.5,12) {$\pi_{W_i}(P(u,v))$};
    \node[onpath] at (p) {};
    \node[onpath] at (q) {};
    \node[above=3bp] at (p) {$\pi_{W_i}(u_{i,j-1})$};
    \node[above=3bp] at (q) {$\pi_{W_i}(u_{i,j})$};
    \node[endpt] at (r) {};
    \node[endpt] at (s) {};
    \node[ongeo] at (c) {};
    \node[ongeo] at (d) {};
    \node at (14,-9)  {$\pi_{W_i}(u)$};
    \node at (75,-9)  {$w_{i,j-1}$};
    \node[text=projstep] at (105.5,-9) {$\leq K_0$};
    \node at (136,-9) {$w_{i,j}$};
    \node at (186,-9) {$\pi_{W_i}(v)$};
    \node[font=\small] at (100,-26)
      {(b)\quad $d_{W_i}(u_{i,j-1},u_{i,j})\leq K_0+2A\leq L$};
  \end{scope}
\end{tikzpicture}%
}
\caption{Projection estimates in
  (a) $\mathcal{C}(Y)$ and (b) $\mathcal{C}(W_i)$.}
\label{fig: projections}
\end{figure}
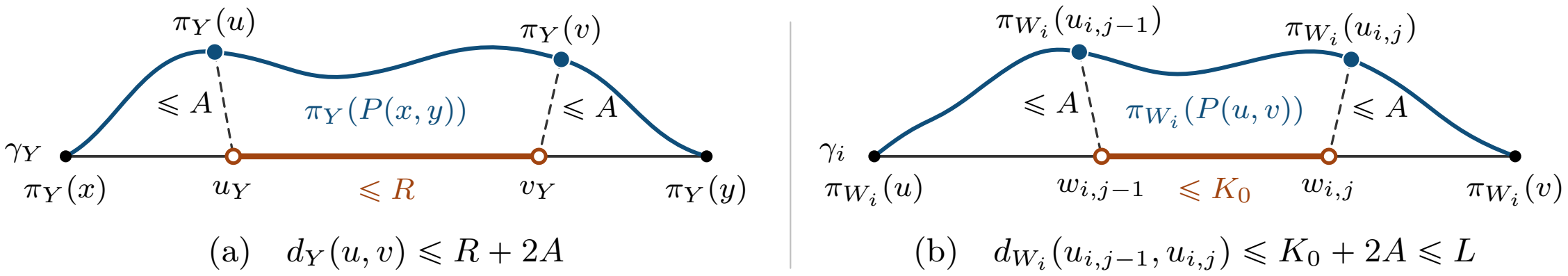

    Let $U=\{u_{i,j}: 1\le j\le n_i-1, 1\le i\le n\}$. Note that there is a natural order on $U$ according to the path order $P(u,v)$. Hence, for any consecutive two points $u',v'\in U$ with respect to this order and any $1\le i\le n$, there exists $1\le j\le n_i$ such that $u_{i,j-1}\le u'\le v'\le u_{i,j}$. By Lemma \ref{Lem: A1} and the triangle inequality, we have $$d_{W_i}(u',v')\le d_{W_i}(u_{i,j-1},u_{i,j})+2A_1\le K_0+2A+2A_1\le L,\ \forall 1\le i\le n.$$ 
    Recall that $d_W(u,v)\le K_0$ for any $W\in \Y\setminus B$. Applying the Morse Lemma gives that $d_W(u',v')\le K_0+2A< L$ for any $W\in \Y\setminus B$. Hence, we obtain that $d_X(u',v')=1$. Since $$|U|\le \sum_{i=1}^n(n_i-1)\le \sum_{i=1}^n\frac{d_{W_i}(u,v)}{K_0}\le \frac{n(R+2A)}{K_0}\le \frac{M(R+2A)}{K_0},$$ the triangle inequality gives that $d_X(u,v)\le \frac{M(R+2A)}{K_0}+2$. 

    By setting $M_2(R)=\frac{M(R+2A)}{K_0}+2$, we complete the proof.
\end{proof}

\begin{corollary}\label{Cor: HypSpace}
    For any sufficiently large $L>0$, the graph $X_L$ is hyperbolic.
\end{corollary}
\begin{proof}
    Fix $L\ge K_0+2A+2A_1$. We apply Theorem \ref{Thm: HypCriterion} to $X_L$. Let $M=\max\{M_1,M_2(L)\}$ where $M_1$ is given by Lemma \ref{Lem: M1} and $M_2$ is given by Lemma \ref{Lem: Path}. Then the local property is given by Lemma \ref{Lem: Path} and the slim triangle property is clear since $d_{X}\le d_{\D}$. 
\end{proof}

\begin{theorem}[Distance formula]\label{Thm: DisFor}
    For any sufficiently large $L$, there exists a constant $c_0=c_0(L)>0$ with the following property. For any $c\ge c_0$ any two vertices $x,y$ in $X_L$, 
        $$d_{X}(x,y)=_{c}\sum_{Y\in \Y}[d_Y(x,y)]_{c}.$$
\end{theorem}
\begin{proof}
    Let $B>0$ be the Behrstock constant given by \cite[Lemma 20.11]{MS13}. Let $c_1=6L+5B$. Fix $c\ge c_1$. Denote $\Y_c=\{Y\in \Y: d_Y(x,y)\ge c\}$. 
    
    On one hand, suppose that $d_X(x,y)=n$ and let $x=z_0,z_1,\cdots,z_n=y$ be a geodesic in $X_L$. For every $Y\in \Y_c$, we define $$I_Y=\{i: d_Y(x,z_i)>L+2B, \ d_Y(z_i,y)>L+2B\}.$$ 

    \begin{claim}
        For every $Y\in \Y_c$, we have $d_Y(x,y)\le 2L|I_Y|.$
    \end{claim}
    \begin{proof}[Proof of the Claim]
        Let $j$ be the minimal index such that $d_Y(z_j,y)\le L+2B$ and $i<j$ be the maximal index such that $d_Y(x,z_i)\le L+2B$. Note that $j\ge i+4+\lfloor B/L\rfloor$ otherwise $$d_Y(x,y)\le d_Y(x,z_i)+d_Y(z_i,z_j)+ d_Y(z_j,Y)\le 2L+4B+(j-i)L< 6L+5B=c_1\le c$$ which is a contradiction to the assumption. By the choices of $i,j$, all these indices $i+1,\cdots,j-1$ belong to $I_Y$. Hence, $|I_Y|\ge j-i-1$. By the triangle inequality again, one has $$d_Y(x,y)\le d_Y(x,z_i)+d_Y(z_i,z_j)+ d_Y(z_j,Y)\le 2L+4B+(j-i)L\le L|I_Y|+3L+4B\le 2L|I_Y|.$$
    \end{proof}

    \begin{claim}
        There exists a constant $s=s(g)>0$ with the following property. For each $1\le k\le n$, there are at most $s$ witnesses $Y\in \Y_c$ such that $k\in I_Y$.
    \end{claim}
    \begin{proof}[Proof of the Claim]
        Let $W,Y\in \Y_c$ satisfy that $k\in I_W\cap I_Y$. Suppose that $W$ and $Y$ overlap. By the Behrstock inequality (see \cite[Lemma 20.11]{MS13}), for each vertex $u$ in $\{x,z_k,y\}$, one of the following two inequalities holds: $$d_W(u,\partial Z)\le B \text{ or } d_Z(u,\partial W)\le B.$$ Then at least two of the three vertices satisfy the same inequality. This, together with the triangle inequality, gives a contradiction to either $k\in I_W\cap I_Y$ or $W,Y\in \Y_c$. Hence, $W$ and $Y$ are nested or disjoint up to isotopy. Since the number of such pairs is uniformly bounded, we complete the proof. 
    \end{proof}

    By combining the above two claims, we have $$\sum_{Y\in \Y}[d_Y(x,y)]_c=\sum_{Y\in \Y_c}d_Y(x,y)\le 2L\sum_{Y\in \Y_c}|I_Y|<2Lsd_X(x,y).$$
    
    On the other hand, suppose that $\sum_{Y\in \Y}[d_Y(x,y)]_{c}=R$. Since $c_1=6L+5B>K_0$, by Lemma \ref{Lem: FiniteW}, $\Y_c$ is finite. Let $\Y_c=\{W_1,\cdots,W_n\}$. As shown in the proof of Lemma \ref{Lem: Path}, $$d_X(x,y)\le 2+\sum_{i=1}^n\frac{d_{W_i}(x,y)}{K_0}\le 2+\frac{R}{K_0}=2+\frac{1}{K_0}\sum_{Y\in \Y}[d_Y(x,y)]_{c}.$$
    Since $\frac{1}{K_0}<2<2Ls$, letting $c_0=\max\{2Ls,c_1\}$ completes the proof.
\end{proof}

\subsection{Acylindricity of $\H_g\curvearrowright X_L$}\label{Subsec: Acylindricity}

We start with an easy lemma.
\begin{lemma}\label{Lem: HypGeo}
    Let $X$ be a $\delta$-hyperbolic space, $h\in \Isom(X)$ and $x,y\in X$. Suppose that $0\le d(x,hx),d(y,hy)\le \epsilon$ for some $\epsilon>0$. Then for any geodesic $\gamma$ connecting $x$ and $y$ and any $u\in \gamma$, $d(u,hu)\le 4\delta+2\epsilon$.
\end{lemma}
\begin{proof}
    This follows easily from the $2\delta$-thin property of the geodesic quadrilateral with four vertices $x,y,hx,hy$.
\end{proof}

Before going on, we recall and fix some constants for clarification. 
\begin{tcolorbox}
\begin{enumerate}
    \item Fix $L\ge K_0+2A+2A_1$. By Corollary \ref{Cor: HypSpace}, there exists a constant $\delta_L>0$ such that $X_L$ is $\delta_L$-hyperbolic.
    \item Once $\epsilon$ is given, we define $\epsilon'=4\delta_L+2\epsilon$, $C_1=C(2L\epsilon')$ where $C$ is given by Lemma \ref{Lem: UniAcy}, and $C'=M_2(K_0+2L\epsilon'+C_1)$ where $M_2$ is given by Lemma \ref{Lem: Path}.
\end{enumerate}
\end{tcolorbox}

\begin{proposition}\label{Prop: AcyAction}
    The action of $\H_g$ on $X_L$ is acylindrical.
\end{proposition}
\begin{proof}
    For any $x,y\in X_L$ and $\epsilon>0$, we denote $$H_{\epsilon}(x,y):=\{h\in \H_g: d_X(x,hx)\le \epsilon,\ d_X(y,hy)\le \epsilon\}.$$ Suppose that $d_X(x,y)\ge C'$. Let $\gamma\subset X_L$ be a geodesic connecting $x$ and $y$ and pick $u,v\in \gamma$ such that $d_X(u,v)=C'$. By Lemma \ref{Lem: HypGeo}, $H_{\epsilon}(x,y)\subseteq H_{\epsilon'}(u,v)$. The following arguments mainly focus on the pair $(u,v)$.
    
    By Lemma \ref{Lem: Path}, since $\diam_{X_L}(P(u,v))\ge d_X(u,v)=C'\ge M_2(K_0+2L\epsilon'+C_1)$, there exists $W\in \Y$ such that $d_W(u,v)>K_0+2L\epsilon'+C_1$. Let $h\in H_{\epsilon'}(u,v)$. Since $d_X(u,hu),d_X(v,hv)\le \epsilon'$, Lemma \ref{Lem: Lipschitz} shows that $d_{hW}(u,hu),d_{hW}(v,hv)\le L\epsilon'$. By the triangle inequality, one has $$d_{hW}(u,v)\ge d_{hW}(hu,hv)-d_{hW}(u,hu)-d_{hW}(v,hv)\ge d_W(u,v)-2L\epsilon'> K_0.$$

    By Lemma \ref{Lem: FiniteW}, since $\sup_{Y\in \Y}d_Y(u,v)\le LC'$ (see Lemma \ref{Lem: Lipschitz}), the above estimate shows that $|H_{\epsilon'}(u,v)W|\le M_0(LC')$. 

    Fix $h_0\in H_{\epsilon'}(u,v)$. Let $h_1\in H_{\epsilon'}(u,v)$ such that $h_0W=h_1W$. Denote $h'=h_0^{-1}h_1$. Then $h'\in \stab_{\H_g}(W)$. By Lemma \ref{Lem: Lipschitz} and the triangle inequality, we know that $d_W(u,h'u),d_W(v,h'v)\le 2L\epsilon'$. Since $d_W(u,v)>C_1= C(2L\epsilon')$, the acylindrical action $\mcg(\widehat W)\curvearrowright \C(W)$ shows that the image of all such $h'$ under $\rho_W$ has a cardinality at most $N(2L\epsilon')$. By Fact \ref{Fact}(1), $|\ker\rho_W|\le 12(g-1)$. This shows that the map $H_{\epsilon'}(u,v)\to \Y$ defined by $h\mapsto hW$ is at most $12(g-1)N(2L\epsilon')$-to-one.

     Therefore, we have $$|H_{\epsilon}(x,y)|\le |H_{\epsilon'}(u,v)|\le 12(g-1)N(2L\epsilon') |H_{\epsilon'}(u,v)W|\le 12(g-1)N(2L\epsilon')M_0(LC').$$ This completes the proof.
\end{proof}

\subsection{Strong $\ah$-accessibility of $\H_g$}\label{subsec: AH-aceesible}

Denote $G=\H_g$. Suppose that $G$ admits an acylindrical action on a hyperbolic space $Z$. Fix base points $z\in Z$ and $m\in \D(V_g)^0$. As shown in the proof of Lemma \ref{Lem: GLEToLE}, $G\curvearrowright Z$ is dominated by $G\curvearrowright \D(V_g)$. That is, there exists a constant $\lambda_0>0$ such that 
\begin{equation}\label{Equ: dominance}
    d_Z(z,hz)\le \lambda_0 d_{\D}(m,hm)+\lambda_0
\end{equation}
for all $h\in G$. 

Denote $r_0:=\diam(\D(V_g)/\H_g)$. We define a map $\eta: \D(V_g)^0\to Z$ as follows. For any $x\in \D(V_g)^0$, there exists $h_x\in G$ such that $d_{\D}(x,h_xm)\le r_0$. We require that $h_m=1$. Then $\eta(x)$ is defined as $h_xz$. Two elementary properties of $\eta$ is given by the following.

\begin{lemma}\label{Lem: eta}
    There exists a constant $\lambda_1>0$ such that for any two vertices $x,y\in \D(V_g)^0$ and $f\in G$,
    \begin{enumerate}
        \item(Coarse equivariance) $d_Z(f\eta(x),\eta(fx))\le \lambda_1$.
        \item($\D$-dominance) $d_Z(\eta(x),\eta(y))\le \lambda_1 d_{\D}(x,y)+\lambda_1$.
    \end{enumerate}
\end{lemma}
\begin{proof}
    By definition, there exist $h_x,h_{fx}\in G$ satisfying $d_{\D}(x,h_xm), d_{\D}(fx,h_{fx}m)\le r_0$ such that $\eta(x)=h_xz$ and $\eta(fx)=h_{fx}z$. By the triangle inequality, $d_{\D}(fh_xm,h_{fx}m)\le 2r_0$. Together with Formula (\ref{Equ: dominance}), one has $$d_Z(f\eta(x),\eta(fx))=d_Z(fh_xz,h_{fx}z)\le 2r_0\lambda_0+\lambda_0.$$

    Let $h_y\in G$ such that $\eta(y)=h_yz$. It follows from Formula (\ref{Equ: dominance}) and the triangle inequality that \begin{align*}
        d_Z(\eta(x),\eta(y))=d_Z(h_xz,h_yz)\le \lambda_0d_{\D}(h_xm,h_ym)+\lambda_0\le \lambda_0d_{\D}(x,y)+2r_0\lambda_0+\lambda_0.
    \end{align*}
    Setting $\lambda_1=2r_0\lambda_0+\lambda_0$ completes the proof.
\end{proof}

\begin{theorem}\label{Thm: LarAcy}
    For all sufficiently large $L$, the action of $G$ on $X_L$ is cobounded and largest acylindrical. In particular, $G$ is strongly $\ah$-accessible.
\end{theorem}

The key to proving the above theorem is the following lemma.
\begin{lemma}\label{Lem: Dis1}
    There exists a constant $\lambda_2>0$ such that for any adjacent pair $x,y\in X_L^0$, $d_Z(\eta(x),\eta(y))\le \lambda_2$.
\end{lemma}

\begin{proof}[Proof of Theorem \ref{Thm: LarAcy} by assuming Lemma \ref{Lem: Dis1}]
    Since the action of $G$ on $\D(V_g)$ is cobounded, so is $G\curvearrowright X_L$. By Corollary \ref{Cor: HypSpace} and Proposition \ref{Prop: AcyAction}, $X_L$ is hyperbolic and $G$ acts acylindrically on $X_L$ for all sufficiently large $L$. It remains to show that the action $G\curvearrowright X_L$ dominates any other acylindrical action of $G$ on a hyperbolic space $Z$.

    Keep all the above notations. For any $h\in G$, by Lemmas \ref{Lem: eta}, \ref{Lem: Dis1} and the triangle inequality, 
    \begin{align*}
        d_Z(z,hz)=d_Z(\eta(m),h\eta(m))\le d_Z(\eta(m),\eta(hm))+\lambda_1\le \lambda_2d_X(m,hm)+\lambda_1.
    \end{align*}
    This completes the proof.
\end{proof}

The remainder of this subsection is to prove Lemma \ref{Lem: Dis1}.

\paragraph{\textbf{Setup:}} Let $x,y$ be two vertices in $\D(V_g)^0$ such that $d_X(x,y)=1$. Let $\gamma\subset \D(V_g)$ be a geodesic from $x$ to $y$. 

The issue is that the length of $\gamma$ may be arbitrarily long. So one can not expect to get Lemma \ref{Lem: Dis1} directly from Lemma \ref{Lem: eta}. 

\begin{lemma}\label{Lem: L1}
    There exists $L_1>0$ independent of $x,y$ such that $d_Y(u,v)\le L_1$ for all $u,v\in \gamma$ and $Y\in \Y$.
\end{lemma}
\begin{proof}
    Since $d_X(x,y)=1$, by definition, $d_Y(x,y)\le L$ for all $Y\in \Y$. Let $M_1>0$ and $P(x,y)$ be given by Lemma \ref{Lem: M1}. As a result of Lemma \ref{Lem: M1}, there exist $u',v'\in P(x,y)$ such that $d_{\D}(u,u'),d_{\D}(v,v')\le M_1$. Let $K>0$ be given by the witness-based distance formula (\ref{Equ: DisFor}). Then $d_{Y}(u,u'),d_{Y}(v,v')\le M_1K+K$. Moreover, as shown in the proof of Lemma \ref{Lem: Path}, $d_Y(u',v')\le L+2A$. By the triangle inequality, one has $$d_Y(u,v)\le d_Y(u,u')+d_Y(u',v')+d_Y(v',v)\le L_1=L+2A+2M_1K+2K.$$
\end{proof}

Before giving the last proof, we classify the vertices of $\gamma$ into two types according to whether they lie in a uniformly bounded neighbourhood of $\pi_W(x)$ or $\pi_W(y)$ for all $W\in \W\setminus \Y$. 
\begin{tcolorbox}
    \begin{itemize}
        \item Let $\delta>0$ be the hyperbolicity constant of $\D(V_g)$.
        \item Fix $\epsilon_0= 2\delta K+K+K_0+A_1$ where $K$ is given by the witness-based distance formula (\ref{Equ: DisFor}), $K_0$ is given by Lemma \ref{Lem: FiniteW} and $A_1$ is given by Lemma \ref{Lem: A1}.
    \end{itemize}
\end{tcolorbox}
A vertex $u\in \gamma$ is called \textit{unmarked} if $$d_W(x,u)\le \epsilon_0 \text{ or } d_W(u,y)\le \epsilon_0$$ for all $W\in \W\setminus \Y$. Otherwise, $u\in \gamma$ is \textit{marked} if there exists $W\in \W\setminus \Y$ such that $$d_W(x,u)> \epsilon_0 \text{ and }d_W(u,y)> \epsilon_0.$$ 
By Lemma \ref{Lem: A1}, $d_W(x,y)>K_0$. As a result of Lemma \ref{Lem: FiniteW}(2), there exists $U_i$ such that $W\subseteq U_i$. In this case, we say $u$ is marked with the index $i$. 


\begin{lemma}\label{Lem: Type1}
    There exists a constant $C_1>0$ independent of $x,y$ with the following property. Let $[u,v]\subseteq \gamma$ be a segment from $u$ to $v$ which consists of unmarked vertices. Then $d_Z(\eta(u),\eta(v))\le C_1$.
\end{lemma}
\begin{proof}
    Keep all the above notations. By definition, for all $W\in \W\setminus\Y$ and $w\in [u,v]$, we have $$d_{W}(x,w)\le \epsilon_0 \text{ or }d_{W}(w,y)\le \epsilon_0.$$ Fix $W\in \W\setminus\Y$. We divide all vertices of $[u,v]$ into two subsets $S_x\cup S_y$ where $$S_x=\{w\in [u,v]: d_W(x,w)\le \epsilon_0\} \text{ and }S_y=\{w'\in [u,v]: d_W(w',y)\le \epsilon_0\}.$$
    If both of $u$ and $v$ lie in the same subset, then $d_W(x,y)\le 2\epsilon_0$. Otherwise, there exist an adjacent pair $w,w'\in [u,v]$ such that $w,w'$ belong to different subsets. WLOG, we assume that $u,w$ (resp. $v,w'$) lie in the same subset. Since $d_{\D}(w,w')=1$, the witness-based distance formula shows that $d_W(w,w')\le 2K$. Therefore, by the triangle inequality, $$d_W(u,v)\le d_W(u,w)+d_W(w,w')+d_W(w',v)\le 4\epsilon_0+2K.$$

    Together with Lemma \ref{Lem: L1}, we obtain that $d_W(u,v)$ is uniformly bounded for all $W\in \W$. According to the witness-based distance formula, this implies that $d_{\D}(u,v)$ is uniformly bounded. By Lemma \ref{Lem: eta}, we complete the proof.
\end{proof}

\begin{lemma}\label{Lem: Type2}
    There exists a constant $C_2>0$ independent of $x,y$ with the following property. Let $u,v\in \gamma$ be two marked vertices with the same index $i$. Then $d_Z(\eta(u),\eta(v))\le C_2$.
\end{lemma}
\begin{proof}
    Keep all the above notations. By definition, there exists $W\subseteq U_i\in \W\setminus\Y$ such that $$d_{W}(x,u)> \epsilon_0 \text{ and }d_{W}(u,y)> \epsilon_0.$$
    
    Let $h\in \ker\rho_{U_i}$. Let $[x,hx]$ (resp. $[y,hy]$) be a geodesic in $\D(V_g)$ from $x$ (resp. $y$) to $hx$ (resp. $hy$). Consider the geodesic quadrilateral consisting of $\gamma,h\gamma,[x,hx],[y,hy]$ in $\D(V_g)$. By the thin quadrilateral property of $\D(V_g)$, $hu$ is $2\delta$-close to $[x,hx]\cup\gamma\cup[y,hy]$.

    \begin{claim}
        $hu$ is $2\delta$-close to $\gamma$.
    \end{claim}
    \begin{proof}[Proof of the Claim]
        Suppose not. Then $hu$ is $2\delta$-close to $[x,hx]\cup[y,hy]$. WLOG, let $hu$ be $2\delta$-close to $[x,hx]$. By the witness-based distance formula, $d_{W}(hu,[x,hx])\le 2\delta K+K$. Since $h\in \ker\rho_{U_i}\le \ker\rho_W$, $hW=W$ and $\pi_W(x)=\pi_W(hx)$. By Lemma \ref{Lem: A1} and the triangle inequality, $$d_W(x,u)=d_W(hu,x)\le d_W(hu,[x,hx])+A_1\le 2\delta K+K+A_1.$$ This is a contradiction to $d_W(x,u)>\epsilon_0$. Hence, $hu$ is $2\delta$-close to $\gamma$.
    \end{proof}

    Similarly, we obtain that $hv$ is $2\delta$-close to $\gamma$. Since $\gamma$ is finite and $\ker\rho_{U_i}$ is infinite, there exists an infinite sequence $\{h_{in}\}$ and two vertices $u',v'\in \gamma$ such that $$d_{\D}(h_{in}u,u')\le 2\delta \text{ and }d_{\D}(h_{in}v,v')\le 2\delta$$ for all $n\in \N$. Denote $f=h_{i0}$ and $f_n=f^{-1}h_{in}$. By the triangle inequality, we have $$d_{\D}(u,f_nu)\le 4\delta \text{ and }d_{\D}(v,f_nv)\le 4\delta.$$ By Lemma \ref{Lem: eta}, we get $$d_{Z}(\eta(u),f_n\eta(u))\le 4\delta\lambda_1+2\lambda_1 \text{ and }d_{\D}(\eta(v),f_n\eta(v))\le 4\delta\lambda_1+2\lambda_1.$$
    Since $\{f_n\}$ is infinite, the acylindricity of $G\curvearrowright Z$ implies that $d_Z(\eta(u),\eta(v))$ is uniformly bounded.
\end{proof}

\begin{proof}[Proof of Lemma \ref{Lem: Dis1}]
    According to the order from $x$ to $y$, we subdivide $\gamma$ as a disjoint union of segments $\bigcup_{j=1}^n\gamma_j$ satisfying:
    \begin{itemize}
        \item the last vertex of $\gamma_j$ and the first vertex of $\gamma_{j+1}$ have different types or marks;
        \item if the first vertex of $\gamma_j$ is unmarked, then every vertex of $\gamma_j$ is unmarked;
        \item if the first vertex of $\gamma_j$ is marked with the index $i$, then the last vertex of $\gamma_j$ is the last vertex in $\gamma$ whose mark is $i$.
    \end{itemize}
    Since the number of different marks is at most $M_0(L)$ by Lemma \ref{Lem: FiniteW}, $n\le 2M_0(L)+1$. By Lemmas \ref{Lem: Type1}, \ref{Lem: Type2}, \ref{Lem: eta} and the triangle inequality, we have $$d_Z(\eta(x),\eta(y))\le M_0(L)C_2+(M_0(L)+1)C_1+2M_0(L)\lambda_1.$$ 
    Setting $\lambda_2=M_0(L)C_2+(M_0(L)+1)C_1+2M_0(L)\lambda_1$ completes the proof.
\end{proof}

By Theorem \ref{Thm: LarAcy}, the handlebody group is strongly $\ah$-accessible. Since the largest acylindrical hyperbolic structure is unique (see \cite[Definition 7.5]{ABO19}), we obtain that 

\begin{corollary}
    For all sufficiently large $L,L'$, there exists a coarsely $G$-equivariant quasi-isometry from $X_L$ to $X_{L'}$.
\end{corollary}

\printbibliography

@misc{AHHW25,
 author = {Naomi Andrew and Sebastian Hensel and Sam Hughes and Richard D. Wade},
 title = {Problems on handlebody groups},
 year = {2025},
 howpublished = {Preprint, {arXiv}:2502.21177 [math.{GR}] (2025)},
 doi = {10.1098/rsos.250502},
 url = {https://arxiv.org/abs/2502.21177},
 arXiv = {arXiv:2502.21177}
}

@article{Osi16,
 author = {Osin, D.},
 title = {Acylindrically hyperbolic groups},
 fjournal = {Transactions of the American Mathematical Society},
 journal = {Trans. Am. Math. Soc.},
 issn = {0002-9947},
 volume = {368},
 number = {2},
 pages = {851--888},
 year = {2016},
 language = {English},
 doi = {10.1090/tran/6343},
 zbMATH = {6560446},
 Zbl = {1380.20048}
}

@article{Abb16,
 author = {Abbott, Carolyn R.},
 title = {Not all finitely generated groups have universal acylindrical actions},
 fjournal = {Proceedings of the American Mathematical Society},
 journal = {Proc. Am. Math. Soc.},
 issn = {0002-9939},
 volume = {144},
 number = {10},
 pages = {4151--4155},
 year = {2016},
 language = {English},
 doi = {10.1090/proc/13101},
 zbMATH = {6619984},
 Zbl = {1367.20041}
}

@article{ABO19,
 author = {Abbott, Carolyn and Balasubramanya, Sahana H. and Osin, Denis},
 title = {Hyperbolic structures on groups},
 fjournal = {Algebraic \& Geometric Topology},
 journal = {Algebr. Geom. Topol.},
 issn = {1472-2747},
 volume = {19},
 number = {4},
 pages = {1747--1835},
 year = {2019},
 language = {English},
 doi = {10.2140/agt.2019.19.1747},
 zbMATH = {7121514},
 Zbl = {1481.20165}
}

@incollection{Hen20,
 author = {Hensel, Sebastian},
 title = {A primer on handlebody groups},
 booktitle = {Handbook of group actions V},
 isbn = {978-1-57146-390-6},
 pages = {143--177},
 year = {2020},
 publisher = {Somerville, MA: International Press; Beijing: Higher Education Press},
 language = {English},
 zbMATH = {7274140},
 Zbl = {1529.20073}
}

@article{Car06,
 author = {Carvalho, Leonardo Navarro},
 title = {Tightness and efficiency of irreducible automorphisms of handlebodies},
 fjournal = {Geometry \& Topology},
 journal = {Geom. Topol.},
 issn = {1465-3060},
 volume = {10},
 pages = {57--95},
 year = {2006},
 language = {English},
 doi = {10.2140/gt.2006.10.57},
 url = {https://eudml.org/doc/127722},
 zbMATH = {5052470},
 Zbl = {1116.57017}
}

@article{MS13,
 author = {Masur, Howard and Schleimer, Saul},
 title = {The geometry of the disk complex},
 fjournal = {Journal of the American Mathematical Society},
 journal = {J. Am. Math. Soc.},
 issn = {0894-0347},
 volume = {26},
 number = {1},
 pages = {1--62},
 year = {2013},
 language = {English},
 doi = {10.1090/S0894-0347-2012-00742-5},
 zbMATH = {6168116},
 Zbl = {1272.57015}
}

@misc{Che26,
 author = {Marissa Chesser},
 title = {When loxodromics are pseudo-{Anosovs} on witnesses},
 year = {2026},
 howpublished = {Preprint, {arXiv}:2602.24179 [math.{GT}] (2026)},
 url = {https://arxiv.org/abs/2602.24179},
 arXiv = {arXiv:2602.24179}
}

@article{BF02,
 author = {Bestvina, Mladen and Fujiwara, Koji},
 title = {Bounded cohomology of subgroups of mapping class groups},
 fjournal = {Geometry \& Topology},
 journal = {Geom. Topol.},
 issn = {1465-3060},
 volume = {6},
 pages = {69--89},
 year = {2002},
 language = {English},
 doi = {10.2140/gt.2002.6.69},
 url = {https://eudml.org/doc/122903},
 zbMATH = {1928904},
 Zbl = {1021.57001}
}

@article{Bow08,
 author = {Bowditch, Brian H.},
 title = {Tight geodesics in the curve complex},
 fjournal = {Inventiones Mathematicae},
 journal = {Invent. Math.},
 issn = {0020-9910},
 volume = {171},
 number = {2},
 pages = {281--300},
 year = {2008},
 language = {English},
 doi = {10.1007/s00222-007-0081-y},
 zbMATH = {5248088},
 Zbl = {1185.57011}
}

@article {McC06,
    AUTHOR = {McCullough, Darryl},
     TITLE = {Homeomorphisms which are {D}ehn twists on the boundary},
   JOURNAL = {Algebr. Geom. Topol.},
  FJOURNAL = {Algebraic \& Geometric Topology},
    VOLUME = {6},
      YEAR = {2006},
     PAGES = {1331--1340},
      ISSN = {1472-2747,1472-2739},
   MRCLASS = {57N10 (57R50)},
  MRNUMBER = {2253449},
MRREVIEWER = {Ken-ichi\ Ohshika},
       DOI = {10.2140/agt.2006.6.1331},
       URL = {https://doi.org/10.2140/agt.2006.6.1331},
}

@article {Zim92,
    AUTHOR = {Zimmermann, Bruno},
     TITLE = {Finite group actions on handlebodies and equivariant
              {H}eegaard genus for {$3$}-manifolds},
   JOURNAL = {Topology Appl.},
  FJOURNAL = {Topology and its Applications},
    VOLUME = {43},
      YEAR = {1992},
    NUMBER = {3},
     PAGES = {263--274},
      ISSN = {0166-8641,1879-3207},
   MRCLASS = {57M60 (30F40 57M50 57S17)},
  MRNUMBER = {1158872},
MRREVIEWER = {Darryl\ McCullough},
       DOI = {10.1016/0166-8641(92)90161-R},
       URL = {https://doi.org/10.1016/0166-8641(92)90161-R},
}

@article {Zim81,
    AUTHOR = {Zimmermann, Bruno},
     TITLE = {\"Uber {H}om\"oomorphismen {$n$}-dimensionaler
              {H}enkelk\"orper und endliche {E}rweiterungen von
              {S}chottky-{G}ruppen},
   JOURNAL = {Comment. Math. Helv.},
  FJOURNAL = {Commentarii Mathematici Helvetici},
    VOLUME = {56},
      YEAR = {1981},
    NUMBER = {3},
     PAGES = {474--486},
      ISSN = {0010-2571,1420-8946},
   MRCLASS = {57S25 (10D07 20E06 20E22)},
  MRNUMBER = {639363},
MRREVIEWER = {C.\ Earle},
       DOI = {10.1007/BF02566224},
       URL = {https://doi.org/10.1007/BF02566224},
}

@article {HPW15,
    AUTHOR = {Hensel, Sebastian and Przytycki, Piotr and Webb, Richard C.
              H.},
     TITLE = {1-slim triangles and uniform hyperbolicity for arc graphs and
              curve graphs},
   JOURNAL = {J. Eur. Math. Soc. (JEMS)},
  FJOURNAL = {Journal of the European Mathematical Society (JEMS)},
    VOLUME = {17},
      YEAR = {2015},
    NUMBER = {4},
     PAGES = {755--762},
      ISSN = {1435-9855,1435-9863},
   MRCLASS = {20F65 (05C25 57M15)},
  MRNUMBER = {3336835},
MRREVIEWER = {Mark\ F.\ Hagen},
       DOI = {10.4171/JEMS/517},
       URL = {https://doi.org/10.4171/JEMS/517},
}

@article {MM00,
    AUTHOR = {Masur, H. A. and Minsky, Y. N.},
     TITLE = {Geometry of the complex of curves. {II}. {H}ierarchical
              structure},
   JOURNAL = {Geom. Funct. Anal.},
  FJOURNAL = {Geometric and Functional Analysis},
    VOLUME = {10},
      YEAR = {2000},
    NUMBER = {4},
     PAGES = {902--974},
      ISSN = {1016-443X,1420-8970},
   MRCLASS = {57M50 (30F60 32G15)},
  MRNUMBER = {1791145},
MRREVIEWER = {Darryl\ McCullough},
       DOI = {10.1007/PL00001643},
       URL = {https://doi.org/10.1007/PL00001643},
}

@book {FM12,
    AUTHOR = {Farb, Benson and Margalit, Dan},
     TITLE = {A primer on mapping class groups},
    SERIES = {Princeton Mathematical Series},
    VOLUME = {49},
 PUBLISHER = {Princeton University Press, Princeton, NJ},
      YEAR = {2012},
     PAGES = {xiv+472},
      ISBN = {978-0-691-14794-9},
   MRCLASS = {57M50 (20F36 20F65 57M07 57N05)},
  MRNUMBER = {2850125},
MRREVIEWER = {Stephen\ P.\ Humphries},
}

@article{Bow14,
 author = {Bowditch, Brian H.},
 title = {Uniform hyperbolicity of the curve graphs},
 fjournal = {Pacific Journal of Mathematics},
 journal = {Pac. J. Math.},
 issn = {1945-5844},
 volume = {269},
 number = {2},
 pages = {269--280},
 year = {2014},
 language = {English},
 doi = {10.2140/pjm.2014.269.269},
 zbMATH = {6382643},
 Zbl = {1330.57023}
}

@article{BHS17,
 author = {Behrstock, Jason and Hagen, Mark F. and Sisto, Alessandro},
 title = {Hierarchically hyperbolic spaces. {I}: {Curve} complexes for cubical groups},
 fjournal = {Geometry \& Topology},
 journal = {Geom. Topol.},
 issn = {1465-3060},
 volume = {21},
 number = {3},
 pages = {1731--1804},
 year = {2017},
 language = {English},
 doi = {10.2140/gt.2017.21.1731},
 zbMATH = {6726511},
 Zbl = {1439.20043}
}
\end{document}